\documentclass[12pt,final,3p,times,nopreprintline]{elsarticle}
\usepackage[T1]{fontenc}
\usepackage{amsmath,amsthm,amssymb}
\usepackage{microtype}
\usepackage[hidelinks]{hyperref}
\usepackage{needspace}
\swapnumbers
\newtheorem{thm}{Theorem}[section]
\newtheorem{lem}[thm]{Lemma}
\newtheorem{cor}[thm]{Corollary}
\newtheorem{proposition}[thm]{Proposition}

\theoremstyle{definition}
\newtheorem{definition}[thm]{Definition}
\newtheorem{example}[thm]{Example}
\newtheorem{remark}[thm]{Remark}
\newcommand{\supp}{\operatorname{supp}}
\newcommand{\co}{\operatorname{co}}
\newcommand{\ex}{\operatorname{ex}}

\begin{document}
	
	\begin{frontmatter}
		\title{Relative Absolute Extremality and a Factor Map Counterexample for Noninvertible Minimal Semiflows}
		
		\author{Xiongping Dai}
		\ead{xpdai@nju.edu.cn}
		\author{Congying Lv}
		\ead{lvcongying@smail.nju.edu.cn}
		\address{School of Mathematics, Nanjing University, Nanjing 210093, People's Republic of China}
		
		\begin{abstract}
			In this paper, we introduce relative absolute extremality for factor maps between compact Hausdorff semiflows. For a factor map $\phi\colon (T,X)\to(T,Y)$ between minimal semiflows, we prove that every $\phi$-distal point is $\phi$-absolutely extremal whenever $X$ is first countable or $(T,X)$ is an inverse limit of metrizable minimal semiflows.
			A product of two minimal one-sided subshifts shows that relative absolute extremality implies neither absolute extremality nor relative distality, and that it need not be preserved under products of factor maps, even when the product semiflow is minimal. We also show that the original cocycle in Shaked-Monderer's construction does not factor through the natural one-sided projection, while every circle skew-product projection onto this one-sided base preserves absolute extremality. Finally, using primitive constant-length substitutions, we construct a factor map between minimal one-sided subshifts whose shift maps are both noninjective. Every point of the extension is absolutely extremal, whereas in the factor absolute extremality is equivalent to distality and the non-absolutely extremal points form a countable dense set.
		\end{abstract}

		\begin{keyword}
			Relative absolute extremality \sep Relative distality \sep Minimal semiflows \sep Substitution dynamical systems
			\MSC[2020] Primary 37B05; Secondary 37B10, 54H15
		\end{keyword}
		
	\end{frontmatter}

	\section{Introduction}
	
	For a compact Hausdorff semiflow $(T,X)$, the canonical embedding $x\mapsto\delta_x$ into the space $\mathcal M^1(X)$ of probability measures sends every point to an extreme point. For a general affine embedding, however, the image of a point need not remain extreme. A point is called absolutely extremal if its image is extreme in every affine embedding. 
	Namioka proved that if $K$ is a distal minimal subset of a compact affine flow $(S,Q)$, then $K=\operatorname{ex}\overline{\operatorname{co}}K$ whenever $Q$ is metrizable or the acting semigroup $S$ is countable \cite[Theorem 2.6]{Namioka1983}. Glasner subsequently proved that every distal point of a compact metric minimal $\mathbb{Z}$-flow is absolutely extremal \cite[Theorem 2.3]{Glasner1985}. For an affine embedding $\psi:X\to Q$, a probability measure $\nu$ represents $x$ if its barycenter is $\psi(x)$. A key step in Glasner's proof is to show that every such representing measure gives full measure to a Borel subset of the proximal cell of $x$. Distality then yields $\nu=\delta_x$.
	On the other hand, Glasner and Maon constructed a minimal flow without absolutely extremal points \cite{GlasnerMaon1986}. These results motivate the study of absolute extremality relative to factor maps and in noninvertible semiflows.
	
	Let $\phi:(T,X)\to(T,Y)$ be an extension between compact Hausdorff semiflows. We say that $x\in X$ is $\phi$-distal if $P[x]\cap\phi^{-1}(\phi(x))=\{x\}$, where $P[x]$ is the proximal cell of $x$; cf. \cite{DaiLiangXiao2021}. 
	Since relative distality restricts proximality only within a fiber, we consider whether it also excludes nontrivial representing measures supported on that fiber. For this purpose, we introduce relative absolute extremality.
	
	For an affine embedding $\psi:X\to Q$ and $y\in Y$, let $Q_{\phi,y}^{\psi}=\overline{\operatorname{co}}(\psi(\phi^{-1}(y)))$. We call $x\in X$ $\phi$-absolutely extremal if $\psi(x)$ is an extreme point of $Q_{\phi,\phi(x)}^{\psi}$ for every affine embedding $\psi$. This reduces to ordinary absolute extremality when $\phi$ is the one-point factor. 
	Our first aim is to extend Glasner's distal-point theorem to this relative setting and to minimal semiflows beyond the metrizable category.
	
	\medskip
	\noindent\textbf{Theorem A (Theorems 3.7 and 3.12).}
	\textit{Let $\phi:(T,X)\to(T,Y)$ be a factor map between compact Hausdorff minimal semiflows. If $x\in X$ is $\phi$-distal, then $x$ is $\phi$-absolutely extremal whenever $X$ is first countable or $(T,X)$ is an inverse limit of metrizable minimal semiflows.}
	\medskip
	
	
	The main step in the inverse-limit argument is to show that the proximal cell of the coordinate image of a relatively distal point meets the image of its original fiber only at that point.
	Since every minimal action of a countable discrete monoid on a compact Hausdorff space admits an inverse-limit representation of metrizable minimal semiflows, Theorem A applies to such actions without any metrizability or first-countability assumption.
	
	Glasner showed that absolute extremality need not be preserved under products, even when the product flow is minimal \cite[\S 3]{Glasner1985}. By adapting his construction to one-sided shifts, we show that relative absolute extremality implies neither absolute extremality nor relative distality. The same construction also shows that relative absolute extremality need not be preserved under products of factor maps.
	
	A different question concerns the behavior of absolute extremality under factor maps. Glasner asked whether the image of an absolutely extremal point must again be absolutely extremal \cite[p.~268, Problem~(3)]{Glasner1985}.
	Shaked-Monderer answered this question negatively by constructing an absolutely extremal minimal flow with a non-absolutely extremal factor \cite{Shaked-Monderer1989}. Her construction uses invertible transformations. We consider the corresponding problem for minimal discrete-time semiflows whose generating maps are both noninjective. The possibility that distinct points have a common forward iterate plays a key role in our construction.
	
	A natural starting point is the one-sided factor of the base flow in Shaked-Monderer's construction. However, the cocycle constructed in \cite[pp. 218--219]{Shaked-Monderer1989} does not factor through the natural projection onto this one-sided base. Moreover, we prove that, for every continuous circle-valued cocycle on this base, the projection from the corresponding circle skew product preserves absolute extremality of points. Thus such one-sided circle skew products cannot provide the desired counterexample.
	
	Using two primitive substitutions of length four and a letter-to-letter code, we construct a factor map between minimal one-sided subshifts. Fiber-cardinality estimates for the four-adic factors and the bound of two on the number of preimages under the shift establish absolute extremality throughout the extension. In the factor, three substitution-fixed points have the same shift image. We show that these points and all their iterated preimages constitute precisely the set of non-absolutely extremal points.
	
	\medskip\Needspace{6\baselineskip}
	\noindent\textbf{Theorem B (Theorem 4.10).}
	\textit{There exist minimal one-sided substitution subshifts $(\sigma,X)$ and $(\sigma,Y)$ with noninjective shift maps and a factor map $\phi:(\sigma,X)\to(\sigma,Y)$ such that every point of $X$ is absolutely extremal, whereas in $Y$ absolute extremality is equivalent to distality and the non-absolutely extremal points form a countable dense subset.}
	\medskip
	
	
	Section~2 gives preliminary results on affine embeddings and representing measures. Section~3 develops relative absolute extremality and proves Theorem~A. Section~4 studies finite-step coalescence and one-sided extensions, and proves Theorem~B.
	
	\section{Preliminaries}\label{preliminary}
	Throughout this paper, all phase spaces are nonempty compact Hausdorff spaces. Put $\mathbb N_0=\{0,1,2,\ldots\}$. Following the conventions in \cite{AuslanderDai2019}, a semiflow $(T,X)$ is a jointly continuous left action of a topological monoid $T$ with identity $e$, satisfying $ex=x$ and $(st)x=s(tx)$. It is minimal if $\overline{Tx}=X$ for every $x\in X$. A factor map, also called an extension, is a continuous equivariant surjection. We write $(F,X)$ for the discrete-time semiflow generated by a continuous self-map $F:X\to X$. 
	
	Let $\Lambda$ be a nonempty directed set. An inverse system of semiflows consists of $(T,X_i)$, $i\in\Lambda$, and factor maps $p_i^j:(T,X_j)\to(T,X_i)$ for $i\leq j$, satisfying $p_i^i=\operatorname{id}_{X_i}$ and $p_i^k=p_i^j\circ p_j^k$ for $i\leq j\leq k$. Its inverse limit $(T,X)=\varprojlim_{i\in\Lambda}(T,X_i)$ is defined on $X=\{(x_i)_{i\in\Lambda}\in\prod_{i\in\Lambda}X_i:p_i^j(x_j)=x_i\text{ for }i\leq j\}$ with the subspace topology and coordinatewise action. The canonical projections $\pi_i:X\to X_i$ are factor maps satisfying $\pi_i=p_i^j\circ\pi_j$.

	An affine semiflow $(T,Q)$ is a jointly continuous action by affine maps on a compact convex subset $Q$ of a Hausdorff locally convex real topological vector space. For a subset $A$ of a locally convex space, we write $\operatorname{co}(A)$ and $\overline{\operatorname{co}}(A)$ for its convex hull and closed convex hull, respectively. An affine embedding $\psi:X\to Q$ is a continuous injective equivariant map satisfying $Q=\overline{\co}(\psi(X))$. We write $\ex Q$ for the set of extreme points of $Q$. 
	By the Krein--Milman theorem and its converse due to Milman, we have $\varnothing\ne\operatorname{ex}Q\subseteq\psi(X)$.

	Two points $x,x'\in X$ are proximal if there are a net $\{t_\alpha\}$ in $T$ and $z\in X$ such that $t_\alpha x\to z$ and $t_\alpha x'\to z$. Put
	$P[x]=\{x'\in X:(x,x')\text{ is proximal}\}.$
	We write $P_X[x]$ when the phase space needs to be specified. A point $x$ is distal if $P[x]=\{x\}$. Relative to an extension $\phi:X\to Y$, $x\in X$ is $\phi$-distal if $P[x]\cap\phi^{-1}(\phi(x))=\{x\}$. For a compact metric discrete-time system, two points are positively asymptotic if $d(F^nx,F^nx')\to0$ as $n\to\infty$. For a compact metric $\mathbb Z$-flow, they are doubly asymptotic if this holds as $|n|\to\infty$.
	
	Let $C(X)$ be the real Banach space of continuous functions on $X$ with the supremum norm, and let $\mathcal M^1(X)\subseteq C(X)^*$ be the weak$^*$-compact convex set of regular Borel probability measures on $X$. Thus $\mu_\alpha\to\mu$ if and only if $\mu_\alpha(f)\to\mu(f)$ for every $f\in C(X)$. We write $\delta_x$ for the point mass at $x$ and $\supp\mu$ for the support of $\mu$. A continuous map $f:X\to Y$ induces the continuous affine map $f_*\mu=\mu\circ f^{-1}$. The induced jointly continuous and affine action on $\mathcal M^1(X)$ is given by $(t_*\nu)(h)=\int_X h(tx)\,d\nu(x)$ for $t\in T$ and $h\in C(X)$; see \cite[Remark 5.1.6]{DFLX}.
	
	For an affine embedding $\psi:X\to Q$, the associated barycenter map is the continuous affine equivariant surjection
	$\beta_\psi:\mathcal M^1(X)\to Q,$ $\beta_\psi(\nu)=\int_X\psi(x)\,d\nu(x).$ A measure $\nu\in\mathcal M^1(X)$ is said to represent $x\in X$ with respect to $\psi$ if $\beta_\psi(\nu)=\psi(x)$.
	A point $x\in X$ is absolutely extremal if $\psi(x)\in\ex Q$ for every affine embedding. A semiflow $(T,X)$ is called absolutely extremal if every point of $X$ is absolutely extremal.
	
	For a nonempty closed subset $F$ of $X$, we identify $\mathcal M^1(F)$ with $\{\nu\in\mathcal M^1(X)\mid\operatorname{supp}\nu\subseteq F\}$ via the affine homeomorphism induced by the inclusion $F\hookrightarrow X$. The following proposition is a direct consequence of \cite[Proposition 2.39 and Theorem 2.40]{LukesMalyNetukaSpurny2010}.
	
	\begin{proposition}\label{prop:barycentric-criterion}
		Let $\psi:X\to Q$ be an affine embedding and let $F\subseteq X$ be a nonempty closed set. The following statements hold.
		\begin{enumerate}
			\item[(i)] $\overline{\co}(\psi(F))=\beta_\psi(\mathcal M^1(F)).$
			\item[(ii)] For every $x\in F$, $\psi(x)\in\operatorname{ex}(\overline{\operatorname{co}}(\psi(F)))$ if and only if $\{\nu\in\mathcal{M}^1(F)\mid\beta_\psi(\nu)=\psi(x)\}=\{\delta_x\}$.
		\end{enumerate}
	\end{proposition}
%
%
	
	The following lemma gives a common sequence along which almost every point eventually lies in every neighborhood of the limiting support.
	
	\begin{lem} [{cf. \cite[Lem.~2.1]{Glasner1985} for discrete-time compact metric flows}] \label{lem:measure_concentration}
		Let $X$ be a compact Hausdorff space, and let $\nu, \mu \in \mathcal{M}^1(X)$ such that $K=\supp\mu$ is a closed $G_\delta$ set. Let $\{T_\alpha\}_{\alpha\in D}$ be a net of Borel measurable maps on $X$ whose pushforwards of $\nu$ are regular Borel measures and such that $(T_\alpha)_*\nu \to \mu$ in the weak$^*$ topology. Then there exist a sequence $(\alpha_k)_{k\geq1}$ in $D$ and a Borel set $A\subseteq X$ with $\nu(A)=1$ such that for every $x\in A$, the sequence $(T_{\alpha_k}x)_{k\geq1}$ eventually lies in every neighborhood of $K$.
	\end{lem}
	
	\begin{proof}
		Write $K=\bigcap_{n\geq1}U_n$ with $U_n$ open. Since $X$ is a compact Hausdorff space, it is normal. Choose open sets $V_n$ inductively so that $K\subseteq V_1\subseteq\overline V_1\subseteq U_1$ and $K\subseteq V_{n+1}\subseteq\overline V_{n+1}\subseteq V_n\cap U_{n+1}$. Then $\bigcap_n\overline V_n=K$. 
		Since $\{\overline{V_n}\}_{n\ge1}$ is a decreasing sequence of compact sets with intersection $K$, every open neighborhood of $K$ contains $\overline{V_n}$ for all sufficiently large $n$.
		By Urysohn's lemma, for each $k\geq1$ there exists $f_k\in C(X,[0,1])$ such that $f_k|_K\equiv1$ and $\supp f_k\subseteq V_k$. 
		Thus $1\geq\nu(T_\alpha^{-1}(V_k))\geq((T_\alpha)_*\nu)(f_k)\to\mu(f_k)=1$.
		Choose $\alpha_k\in D$ such that
		$\nu(T_{\alpha_k}^{-1}(V_k))>1-2^{-k}$, and put $E_k=T_{\alpha_k}^{-1}(V_k)$.
		The selected maps need not form a subnet of $\{T_\alpha\}_{\alpha\in D}$.
		
		Since $\sum_{k=1}^{\infty}\nu(E_k^c)<\infty$, the Borel--Cantelli lemma yields $\nu(A)=1$, where $A=\bigcup_{n\ge1}\bigcap_{k\ge n}E_k$.
		For every $x\in A$, we have $T_{\alpha_k}x\in V_k$ for all sufficiently large $k$. Consequently, $T_{\alpha_k}x$ eventually lies in every neighborhood of $K$.
	\end{proof}

	\begin{cor} \label{cor:proximal_first_countable}
		Let $(T,X)$ be a compact Hausdorff semiflow and let $z\in X$ be such that $\{z\}$ is a $G_\delta$ set. Let $\nu\in\mathcal M^1(X)$ and suppose that $t_{\alpha*}\nu\to\delta_z$ for a net $\{t_\alpha\}_{\alpha\in D}$ in $T$. Then there exist a Borel set $A\subseteq X$ and a sequence of indices $\{\alpha_k\}$ such that $\nu(A) = 1$ and $\lim_k t_{\alpha_k}x = z$ for every $x \in A$. In particular, any two points in $A$ are mutually proximal.
	\end{cor}
	\begin{proof}
		Apply Lemma~\ref{lem:measure_concentration} with $\mu=\delta_z$.
	\end{proof}
	
	\begin{lem} \label{minimality-limit}
		Let $(T, X)$ be a minimal semiflow on a compact Hausdorff space and $\psi: X \to Q$ an affine embedding. Let $x_0 \in X$ and $\nu \in \mathcal{M}^1(X)$ with $\beta_\psi(\nu) = \psi(x_0)$. There exist $z\in X$ and a net $\{t_\alpha\}\subseteq T$ such that $\lim_\alpha t_\alpha x_0=z$ and $\lim_\alpha t_{\alpha*}\nu = \delta_z$. If $X$ is in addition first countable, then there is a Borel set $A \subseteq P[x_0]$ such that $\nu(A) = 1$ and $x_0\in A$.
	\end{lem}
	
	\begin{proof}
		By the Krein--Milman theorem and Milman's converse, $\varnothing\neq\operatorname{ex}Q\subseteq\psi(X)$. Choose $z\in X$ with $\psi(z)\in\ex Q$. 
		By minimality, there is a net $\{t_\alpha\} \subseteq T$ such that $\lim_\alpha t_\alpha x_0 = z$. By weak$^*$ compactness of $\mathcal M^1(X)$, we may pass to a subnet and assume that $(t_\alpha)_*\nu\to\nu^*\in\mathcal M^1(X)$.
		By continuity and equivariance of the barycenter map, 
		$\beta_\psi(\nu^*) = \lim_\alpha \beta_\psi(t_{\alpha*}\nu) = \lim_\alpha t_\alpha \beta_\psi(\nu) = \lim_\alpha t_\alpha \psi(x_0) = \psi(z).$
		By Proposition \ref{prop:barycentric-criterion}(ii), applied with $F=X$, we have $\nu^* = \delta_z$ in $\mathcal{M}^1(X)$.
		
		If $X$ is also first countable, then $\{z\}$ is a $G_\delta$ set. Put $\widetilde{\nu}=\frac12(\nu+\delta_{x_0})$. Then $(t_\alpha)_*\widetilde{\nu}\to\delta_z$. By Corollary \ref{cor:proximal_first_countable}, there exist a sequence of indices $\{\alpha_k\}_{k\geq1}$ and a Borel set $A\subseteq X$ such that $\widetilde{\nu}(A)=1$ and $t_{\alpha_k}a\to z$ for every $a\in A$. Since $\widetilde{\nu}(A)=1$, we have $\nu(A)=1$ and $x_0\in A$. Therefore $t_{\alpha_k}x_0\to z$ and $t_{\alpha_k}a\to z$ for every $a\in A$, so $A\subseteq P[x_0]$.
		
	\end{proof}
	
	\section{Relative Absolute Extremality}\label{relatively-distal}
	We introduce relative absolute extremality and establish its relation to absolute extremality and relative distality.

	\begin{definition}\label{def:relative_extremality}
		Let $\phi:(T,X)\to(T,Y)$ be an extension between compact Hausdorff semiflows. For each affine embedding $\psi:X\to Q$ and each $y\in Y$, let $Q^\psi_{\phi,y}:=\overline{\operatorname{co}}(\psi(\phi^{-1}(y)))$.
		A point $x_0\in X$ is called $\phi$-absolutely extremal if $\psi(x_0)\in\operatorname{ex}Q_{\phi,\phi(x_0)}^\psi$ for every affine embedding $\psi:X\to Q$.
	\end{definition}
	
	\begin{remark}
		By equivariance of $\psi$ and affinity of the action on $Q$, we have $tQ^\psi_{\phi,y}\subseteq Q^\psi_{\phi,ty}$ for every $t\in T$. Thus the closed convex hull of an individual fiber need not be $T$-invariant.
		By Proposition~2.1, a point $x_0\in X$ is $\phi$-absolutely extremal if and only if, for every affine embedding $\psi:X\to Q$, the only measure in $\mathcal{M}^1(\phi^{-1}(\phi(x_0)))$ representing $x_0$ is $\delta_{x_0}$.
	\end{remark}
	
	\begin{remark} \label{rem:reduction_to_absolute}
		If $\phi^{-1}(\phi(x_0))=\{x_0\}$, then $x_0$ is $\phi$-absolutely extremal. 
		For the one-point factor, relative absolute extremality reduces to absolute extremality.
		Absolute extremality implies $\phi$-absolute extremality for every extension $\phi$, but the converse fails in general, as Example~\ref{ex:relative_nonabsolute} shows. Moreover, let $\phi\colon X\to Y$ and $\eta\colon Y\to Z$ be extensions. Since $\phi^{-1}(\phi(x))\subseteq(\eta\circ\phi)^{-1}((\eta\circ\phi)(x))$, every $(\eta\circ\phi)$-absolutely extremal point is $\phi$-absolutely extremal.
		
		
	\end{remark}
	
	\begin{lem}\label{lem:two-point-criteria}
		Let $\phi:(T,X)\to(T,Y)$ be an extension between compact Hausdorff semiflows, let $x\in X$, and $H_x=\phi^{-1}(\phi(x))$. Each of the following conditions implies that $x$ is $\phi$-absolutely extremal.
		\begin{enumerate}
			\item[(i)] $|H_x|\leq2$.
			\item[(ii)] $(T,X)$ is minimal, $X$ is first countable, and $|P[x]\cap H_x|\leq2$.
			\item[(iii)] There exists $t\in T$ such that $tx$ is $\phi$-absolutely extremal and $|H_x\cap t^{-1}(\{tx\})|\leq2$.
		\end{enumerate}
		The corresponding statements for absolute extremality follow by taking the one-point factor.
	\end{lem}
	
	\begin{proof}
		Fix an affine embedding $\psi:X\to Q$ and $\nu\in\mathcal M^1(H_x)$ with $\beta_\psi(\nu)=\psi(x)$. By Proposition~\ref{prop:barycentric-criterion}, it suffices to prove $\nu=\delta_x$. We first observe that if $F\subseteq H_x$ is a Borel set, $x\in F$, $|F|\le2$, and $\nu(F)=1$, then $\nu=\delta_x$. Indeed, the case $F=\{x\}$ is immediate. Otherwise, write $F=\{x,z\}$ with $z\ne x$ and $\nu=\lambda\delta_x+(1-\lambda)\delta_z$, where $0\le\lambda\le1$. Then
		$
		(1-\lambda)(\psi(z)-\psi(x))=0.
		$
		Since $\psi$ is injective, $\lambda=1$, and hence $\nu=\delta_x$.

		Under (i), the conclusion follows by taking $F=H_x$.
		Under (ii), Lemma~\ref{minimality-limit} provides a Borel set $A\subseteq P[x]$ with $\nu(A)=1$ and $x\in A$. Let $F=A\cap H_x$. Then $x\in F$, $\nu(F)=1$ and $|F|\le2$, so $\nu=\delta_x$.
		Under (iii), the equivariance of $\phi$ implies $t_*\nu\in\mathcal M^1(H_{tx})$. Moreover,
		$\beta_\psi(t_*\nu)=t\beta_\psi(\nu)=t\psi(x)=\psi(tx).$
		Since $tx$ is $\phi$-absolutely extremal, Proposition~\ref{prop:barycentric-criterion} yields $t_*\nu=\delta_{tx}$. Hence,
		$\nu(H_x\cap t^{-1}(\{tx\}))=\nu(t^{-1}(\{tx\}))=1.$
		Taking $F=H_x\cap t^{-1}(\{tx\})$, we have $x\in F$ and $|F|\le2$, so $\nu=\delta_x$.
	\end{proof}
	\begin{example}[Relative absolute extremality without absolute extremality or relative distality]\label{ex:relative_nonabsolute}
		We adapt Glasner's product construction \cite[\S3]{Glasner1985} to one-sided shifts. Choose $\alpha,\gamma\in(0,1)$ such that $1,\alpha,\gamma$ are linearly independent over $\mathbb Q$. For $\rho\in\{\alpha,\gamma\}$, put
		\[
		a_\rho(n)=\operatorname{sgn}\cos(2\pi n\rho),\qquad
		X_\rho=\overline{\{\sigma^n a_\rho:n\in\mathbb N_0\}}
		\subseteq\{-1,1\}^{\mathbb N_0},
		\]
		where $\sigma$ is the left shift, and write $\mathbb T=\mathbb R/\mathbb Z$.
		
		Let $G_\rho=\overline{\{(n\rho,\sigma^n a_\rho):n\ge0\}}\subseteq\mathbb T\times X_\rho$. For every $(\xi,z)\in G_\rho$, we have $z(k)=\operatorname{sgn}\cos(2\pi(\xi+k\rho))$ whenever the cosine is nonzero. If $\xi\ne\eta$, the set $\{t\in\mathbb T:\cos(2\pi(\xi+t))\cos(2\pi(\eta+t))<0\}$ is nonempty and open. By density of $\{k\rho:k\ge0\}$, there exists $k\ge0$ for which the two signs differ. Thus the second projection $\operatorname{pr}_2:G_\rho\to X_\rho$ is injective. It is also surjective by the definition of $X_\rho$, and hence is a homeomorphism. Define $p_\rho=\operatorname{pr}_1\circ\operatorname{pr}_2^{-1}$. Then $p_\rho$ is continuous and satisfies $p_\rho(\sigma z)=p_\rho(z)+\rho$. Since its image contains the dense set $\{n\rho:n\ge0\}$, it is a factor map onto $(R_\rho,\mathbb T)$, where $R_\rho(\xi)=\xi+\rho$.
		
		For fixed $\xi$, if $\cos(2\pi(\xi+k\rho))=\cos(2\pi(\xi+\ell\rho))=0$ for distinct $k,\ell\geq0$, then $(k-\ell)\rho\in\frac12\mathbb{Z}$, contrary to irrationality. Thus at most one coordinate is undetermined by the phase $\xi$, and every fiber of $p_\rho$ contains at most two points. By approaching $1/4$ along the positive rotation orbit from its two sides, we obtain two points in $p_\rho^{-1}(1/4)$ with different zeroth coordinates. Since all positive coordinates are uniquely determined by the phase $1/4$, this fiber consists of exactly two points differing only at coordinate $0$. The fibers over $n\rho$, $n\geq0$, are singletons.

		Let $X=X_\alpha\times X_\gamma$, $S=\sigma\times\sigma$, and $p=p_\alpha\times p_\gamma$. 
		By the linear independence of $1,\alpha,\gamma$ over $\mathbb Q$, the rotation $R_\alpha\times R_\gamma$ is minimal, and the union of the singleton fibers of $p$ is dense in $X$, since it contains all pairs $(\sigma^m a_\alpha,\sigma^n a_\gamma)$ with $m,n\ge0$.
		If $K\subseteq X$ is nonempty, closed and $S$-invariant, minimality of the rotation gives $p(K)=\mathbb T^2$. Thus $(\sigma^m a_\alpha,\sigma^n a_\gamma)\in K$ for all $m,n\geq0$, whence $K=X$. Hence $(S,X)$ is minimal.
		
		Let $\phi:X\to X_\alpha$ be the first-coordinate projection. Since $(R_\gamma,\mathbb T)$ is distal,
		\[
		P_X[(x,y)]\cap\phi^{-1}(x)
		\subseteq\{x\}\times p_\gamma^{-1}(p_\gamma(y))
		\]
		for every $(x,y)\in X$. The right-hand side has at most two points. By Lemma~\ref{lem:two-point-criteria}(ii), every point of $X$ is $\phi$-absolutely extremal.
		
		Write $p_\alpha^{-1}(1/4)=\{x^+,x^-\}$ and $p_\gamma^{-1}(1/4)=\{y^+,y^-\}$, with $x^+(0)=y^+(0)=1$ and $x^-(0)=y^-(0)=-1$. Each pair agrees at all positive coordinates. Define $\Psi:X\to\mathbb R^{\mathbb N_0}$ by $\Psi(x,y)(n)=x(n)+y(n)/10$, and put $Q_0=\overline{\co}(\Psi(X))$. The four possible coordinate values are distinct, so $\Psi$ is injective. The set $Q_0$ is a compact convex subset of $[-11/10,11/10]^{\mathbb N_0}$. Since the shift is continuous and linear and $\Psi\circ S=\sigma\circ\Psi$, we have $\sigma Q_0\subseteq Q_0$. Hence $\Psi\colon X\to Q_0$ is an affine embedding. The three sequences $\Psi(x^+,y^-)$, $\Psi(x^+,y^+)$ and $\Psi(x^-,y^-)$ agree at every positive coordinate, while their zeroth coordinates are $9/10$, $11/10$ and $-11/10$, respectively. Hence
		$
		\Psi(x^+,y^-)=\frac{10}{11}\Psi(x^+,y^+)+\frac1{11}\Psi(x^-,y^-),
		$
		and the point $(x^+,y^-)$ is not absolutely extremal. The distinct points $(x^+,y^-)$ and $(x^+,y^+)$ have the same image under both $\phi$ and $S$, so $(x^+,y^-)$ is not $\phi$-distal. Thus $\phi$-absolute extremality implies neither absolute extremality nor $\phi$-distality. Both $S$ and the shift on $X_\alpha$ are noninjective.
	\end{example}
	
	\begin{remark}\label{rem:relative-product}
		The products in Example~\ref{ex:relative_nonabsolute} carry the diagonal $\mathbb N_0$-action. Relative absolute extremality is not preserved under products of factor maps. Indeed, in Example~\ref{ex:relative_nonabsolute}, every point of $X_\rho$ is $p_\rho$-absolutely extremal by Lemma~\ref{lem:two-point-criteria}(i). For $\Pi=p_\alpha\times p_\gamma$, however, the three points $(x^+,y^-)$, $(x^+,y^+)$ and $(x^-,y^-)$ belong to the same $\Pi$-fiber. The displayed convex combination proves that $(x^+,y^-)$ is not $\Pi$-absolutely extremal.
		Both the product system and its rotation factor are minimal. 
		
	\end{remark}
	
	\begin{thm} \label{thm:lifting_first_countable}
		Let $\phi : (T, X) \to (T, Y)$ be an extension between compact Hausdorff minimal semiflows, with $X$ first countable. If $x_0 \in X$ is a $\phi$-distal point, then $x_0$ is $\phi$-absolutely extremal.
	\end{thm}
	\begin{proof}
		Since $P[x_0]\cap\phi^{-1}(\phi(x_0))=\{x_0\}$, the conclusion follows from Lemma~\ref{lem:two-point-criteria}(ii).
	\end{proof}

	\begin{cor} \label{cor:first_countable_absolute}
		Let $(T, X)$ be a compact Hausdorff minimal semiflow, where $X$ is first countable. Then every distal point $x \in X$ is absolutely extremal.
	\end{cor}
	\begin{proof}
		Apply Theorem~\ref{thm:lifting_first_countable} to the one-point factor and use Remark~\ref{rem:reduction_to_absolute}.
	\end{proof}
	
	For the inverse-limit argument, relative distality must be controlled on the image of a fiber in a coordinate space. We use the enveloping semigroup and recall the required facts; see \cite[\S 1.1.5]{AuslanderDai2019} and \cite{Ellis1969}. 
	For the relation between distality and strong rigidity in flows and semiflows, see \cite{NagarSingh2021}.
	
	The enveloping semigroup $E(X)$ is the closure of the transition maps in $X^X$, with the topology of pointwise convergence. Composition makes it a compact right-topological semigroup. Let $M$ be a minimal left ideal of $E(X)$, and put $J(M)=\{u\in M:u^2=u\}$. Then $J(M)\ne\emptyset$. An idempotent belonging to a minimal left ideal is called a minimal idempotent. If $(T,X)$ is minimal, then $Mx=X$ for every $x\in X$, and for each $x\in X$ there exists $u\in J(M)$ with $ux=x$.
	
	A point $x\in X$ is almost periodic if its orbit closure $\overline{Tx}$ is minimal. Every point fixed by a minimal idempotent is almost periodic. Thus, if $u\in J(M)$ fixes both $x$ and $x'$, the orbit closure of $(x,x')$ under the diagonal action is minimal. If $(x,x')$ is also proximal, this orbit closure meets the diagonal, and hence $x=x'$.
	
	For a factor map $\pi:(T,X)\to (T,Z)$, there is a continuous surjective semigroup homomorphism $\rho_\pi:E(X)\to E(Z)$ characterized by $\rho_\pi(p)\pi(x)=\pi(px)$. It maps minimal left ideals onto minimal left ideals and maps their idempotents to idempotents. We write $pz$ for $\rho_\pi(p)z$ when the factor is understood.
	We use the following idempotent characterization of relative distality; cf. \cite[Lemma~1.1]{DaiLiangXiao2021}.
	
	\begin{proposition}\label{prop:algebraic_distal}
		Let $\phi : (T, X) \to (T, Y)$ be an extension between minimal semiflows. A point $x \in X$ is $\phi$-distal if and only if $ux = x$ for every idempotent $u \in E(X)$ satisfying $u \phi(x) = \phi(x)$.
	\end{proposition}
	
	\begin{proof}
		Let $y = \phi(x)$.
		For necessity, suppose $x$ is $\phi$-distal and $u\in E(X)$ is an idempotent such that $uy=y$. Choose a net $\{t_\alpha\}\subseteq T$ converging pointwise to $u$. Then $t_\alpha(x,ux)\to(ux,ux)$, and $ux\in P[x]\cap\phi^{-1}(y)$, because $\phi(ux)=uy=y$. Therefore $ux=x$.
		
		Conversely, assume $ux=x$ for every idempotent with $uy=y$. Let $x'\in P[x]\cap\phi^{-1}(y)$. Choose a minimal left ideal $M$ and $v\in J(M)$ with $vx'=x'$. Then $vy=\phi(vx')=y$, so $vx=x$. The proximal pair $(x,x')$ is fixed by the minimal idempotent $v$ and is therefore almost periodic. Thus $x=x'$, proving relative distality.
	\end{proof}
	
	\begin{lem}[{cf.~\cite[Thm.~3.7]{DaiLiangXiao2021}}]\label{lem:projection_distal}
		Let $\phi:(T,X)\to(T,Y)$ and $\pi:(T,X)\to(T,Z)$ be extensions between minimal semiflows. If $x_0$ is $\phi$-distal, then $P_Z[\pi(x_0)]\cap\pi(\phi^{-1}(\phi(x_0)))=\{\pi(x_0)\}$.
	\end{lem}
	
	\begin{proof}
		Let $y_0=\phi(x_0)$ and $z\in\phi^{-1}(y_0)$ with $\pi(z)\in P_Z[\pi(x_0)]$. Choose a minimal left ideal $M\subseteq E(X)$ and $u\in J(M)$ with $uz=z$. Then $uy_0=\phi(uz)=y_0$, and $ux_0=x_0$ by Proposition~\ref{prop:algebraic_distal}. Consequently, $(\rho_\pi(u)\pi(x_0),\rho_\pi(u)\pi(z))=(\pi(x_0),\pi(z))$, and the pair $(\pi(x_0),\pi(z))$ is almost periodic. Since this pair is also proximal, its orbit closure meets the diagonal. Hence $\pi(z)=\pi(x_0)$.
	\end{proof}
	
	\begin{lem}[{cf.~\cite[Lem.~4.13]{DFLX}}]\label{quasisepareble}
		Let $X=\varprojlim_{i\in\Lambda}X_i$ be an inverse limit of compact Hausdorff spaces over a directed set, with canonical projections $\pi_i:X\to X_i$. Then the map $\nu\mapsto((\pi_i)_*\nu)_{i\in\Lambda}$ is an affine homeomorphism from $\mathcal M^1(X)$ onto $\varprojlim_{i\in\Lambda}\mathcal M^1(X_i)$. In particular, a probability measure on $X$ is determined by its coordinate projections.
	\end{lem}
	
	\begin{thm} \label{thm:lifting_inverse_limit}
		Let $\phi : (T, X) \to (T, Y)$ be an extension between minimal semiflows on compact Hausdorff spaces, where $(T, X)$ is an inverse limit of metrizable minimal semiflows. If $x_0 \in X$ is a $\phi$-distal point, then $x_0$ is $\phi$-absolutely extremal in $X$.
	\end{thm}
	\begin{proof}
		Let $y_0=\phi(x_0)$. Suppose, for a contradiction, that $x_0$ is not $\phi$-absolutely extremal. Then there exists an affine embedding $\psi:X\to Q$ such that $\psi(x_0)$ is not an extreme point of $Q^\psi_{\phi,y_0}$. By Proposition \ref{prop:barycentric-criterion}, there exists a probability measure $\nu\in\mathcal M^1(\phi^{-1}(y_0))$ satisfying $\nu\ne\delta_{x_0}$ and $\beta_\psi(\nu)=\psi(x_0).$
		By Lemma \ref{minimality-limit}, there are $z\in X$ and a net $\{t_\alpha\}\subseteq T$ such that $t_\alpha x_0\to z$ and $(t_\alpha)_*\nu\to\delta_z$.
		Let $(T,X)=\varprojlim_i(T,X_i)$, where $(T,X_i)$ is metrizable and minimal, and let $x_i=\pi_i(x_0)$.

		Since $\nu\ne\delta_{x_0}$, Lemma~\ref{quasisepareble} yields $\nu_j:=(\pi_j)_*\nu\ne\delta_{x_j}$, for some $j\in\Lambda$.
		By equivariance and continuity of $\pi_j$ and $(\pi_j)_*$, 
		we have $t_\alpha x_j\to z_j$ and $(t_\alpha)_*\nu_j\to\delta_{z_j}$, where $z_j=\pi_j(z)$.
		Let $\widetilde\nu_j=\frac12(\nu_j+\delta_{x_j})$. It follows that $(t_\alpha)_*\widetilde\nu_j\to\delta_{z_j}$.
		
		By Corollary~\ref{cor:proximal_first_countable}, there exist a sequence of indices $(\alpha_k)_{k\geq1}$ and a Borel set $A\subseteq X_j$ with $\widetilde{\nu}_j(A)=1$ such that $t_{\alpha_k}a\to z_j$ for every $a\in A$. Since $x_j\in A$ and $\nu_j(A)=1$, we have $A\subseteq P_{X_j}[x_j]$. Moreover, $\operatorname{supp}\nu_j\subseteq\pi_j(\phi^{-1}(y_0))$. Lemma~\ref{lem:projection_distal} now gives $A\cap\pi_j(\phi^{-1}(y_0))=\{x_j\}$, so $\nu_j(\{x_j\})=1$, contrary to the choice of $j$.	
	\end{proof}
	
	\begin{cor}\label{cor:discrete_time}
		Let $T$ be a countable discrete monoid and $\phi:(T,X)\to(T,Y)$ an extension between compact Hausdorff minimal semiflows. Then every $\phi$-distal point of $X$ is $\phi$-absolutely extremal. In particular, this holds for discrete-time actions with $T=\mathbb N_0$ or $T=\mathbb Z$, without any metrizability or first-countability assumption on $X$. Consequently, every distal point of a compact Hausdorff minimal discrete-time semiflow is absolutely extremal.
	\end{cor}
	
	\begin{proof}
		For every finite $H\subseteq C(X)$, let $\Phi_H(x)=(f(tx))_{(f,t)\in H\times T}$ and $X_H=\Phi_H(X)$. Since $H\times T$ is countable, $X_H$ is compact metrizable, and $(sz)_{(f,t)}=z_{(f,ts)}$ defines a continuous $T$-action with $\Phi_H(sx)=s\Phi_H(x)$. For $H\subseteq K$, coordinate restriction gives a factor map $X_K\to X_H$.
		The canonical map $\Phi:X\to\varprojlim_HX_H$ is injective because $e\in T$ and $C(X)$ separates points. 
		For a compatible family $(z_H)_H$, let $H_1,\ldots,H_m$ be finite subsets of $C(X)$ and put $K=\bigcup_{\ell=1}^m H_\ell$. By compatibility, the nonempty closed set $\Phi_K^{-1}(\{z_K\})$ is contained in $\bigcap_{\ell=1}^m\Phi_{H_\ell}^{-1}(\{z_{H_\ell}\})$. Hence the family $\{\Phi_H^{-1}(\{z_H\})\}_H$ has the finite-intersection property. By compactness, there exists $x\in X$ such that $\Phi_H(x)=z_H$ for every $H$. Thus $\Phi$ is surjective. Since $\Phi$ is also continuous, injective and equivariant, it is an isomorphism of semiflows from $(T,X)$ onto $\varprojlim_H(T,X_H)$. Each $(T,X_H)$ is minimal as a factor of $(T,X)$, so Theorem \ref{thm:lifting_inverse_limit} applies. The assertion for absolute extremality follows by taking the one-point factor.
		
	\end{proof}
	
	\begin{remark}\label{rem:relative-distal-products}
		Let $\phi_i:(T,X_i)\to(T,Y_i)$ be extensions and let $x_i$ be $\phi_i$-distal for $i=1,2$. The point $(x_1,x_2)$ is $(\phi_1\times\phi_2)$-distal, since a proximal pair in a product projects to proximal pairs in both coordinates. 
		If $(T,X_1\times X_2)$ is minimal and either $X_1\times X_2$ is first countable or the product system is an inverse limit of metrizable minimal semiflows, then $(x_1,x_2)$ is $(\phi_1\times\phi_2)$-absolutely extremal by Theorem~\ref{thm:lifting_first_countable} or Theorem~\ref{thm:lifting_inverse_limit} respectively.
		For countable discrete $T$, Corollary~\ref{cor:discrete_time} removes the topological restriction. Minimality of the product is still required.
	\end{remark}
	
	\section{A Factor Map Counterexample for Minimal Semiflows}\label{counterexample}
	We consider factor maps between minimal systems with noninjective generating maps. We establish a sufficient condition for failure of absolute extremality based on finite-step coalescence. It applies both to the one-sided circle skew products and to the factor in the substitution counterexample.
	
	\subsection{A Criterion Based on Finite-Step Coalescence}
	Glasner and Maon \cite[Proposition 1.1]{GlasnerMaon1986} used triples of doubly asymptotic points to construct affine embeddings of minimal flows. We adapt their quotient construction to discrete-time semiflows in which three forward orbits coalesce after finitely many steps. In this case, the required invariant subspace is finite-dimensional, and neither minimality nor metrizability is needed.
	
	\begin{proposition}\label{prop:finite-coalescence}
		Let $X$ be a compact Hausdorff space and $F:X\to X$ a continuous map. Suppose that $x_0,y_0,z_0\in X$ and there exists an integer $N\geq1$ such that $F^Nx_0=F^Ny_0=F^Nz_0,$
		and the set $\{F^nx_0,F^ny_0,F^nz_0:0\leq n<N\}$ consists of exactly $3N$ distinct points. Then there exists an affine embedding $\psi\colon(F,X)\to(\widetilde F,Q)$ such that $\psi(x_0)=\frac12(\psi(y_0)+\psi(z_0))$. In particular, none of $x_0,y_0,z_0$ is absolutely extremal. Moreover, if $\phi\colon(F,X)\to(G,Y)$ is a factor map and $\phi(x_0)=\phi(y_0)=\phi(z_0)$, none of $x_0,y_0,z_0$ is $\phi$-absolutely extremal.
	\end{proposition}
	
	\begin{proof}
		Let $C(X)^*$ be the dual space of $C(X)$, equipped with the weak$^*$ topology.
		For each $0\leq n<N$, put $\eta_n=\delta_{F^nx_0}-\frac12(\delta_{F^ny_0}+\delta_{F^nz_0})$, and let $V$ be the linear subspace of $C(X)^*$ generated by $\{\eta_n:0\leq n<N\}$. Since $V$ is finite-dimensional, it is weak* closed.
		For $\mu\in C(X)^*$, define $F_*\mu\in C(X)^*$ by $(F_*\mu)(f)=\mu(f\circ F)$ for every $f\in C(X)$.
		By hypothesis, we have $F_*\eta_n=\eta_{n+1}$ for $0\leq n<N-1$, and $F_*\eta_{N-1}=\delta_{F^Nx_0}-\frac12(\delta_{F^Ny_0}+\delta_{F^Nz_0})=0$.	Thus $F_*V\subseteq V$.
		
		Let $\pi:C(X)^*\to E=C(X)^*/V$ be the quotient map. Define $\psi(x)=\pi(\delta_x)$ for each $x\in X$. The map $\psi$ is continuous. Since $V$ is weak* closed, $E$ is a Hausdorff locally convex space. Put $Q=\pi(\mathcal M^1(X))$. Since $\mathcal M^1(X)$ is weak* compact and convex, $Q$ is a compact convex subset of $E$. Since $\mathcal M^1(X)=\overline{\operatorname{co}}\{\delta_x:x\in X\}$ in the weak* topology, we have $Q=\overline{\operatorname{co}}(\psi(X))$.
		
		Since $F_*V\subseteq V$, the pushforward map $F_*:C(X)^*\to C(X)^*$ induces a well-defined continuous linear map $\widetilde F:E\to E$ given by $\widetilde F(\pi(\mu))=\pi(F_*\mu)$.
		Since $F_*(\mathcal M^1(X))\subseteq \mathcal M^1(X)$, we have $\widetilde F(Q)\subseteq Q$. Thus the restriction of $\widetilde F$ to $Q$ is a continuous affine map, and $(\widetilde F,Q)$ is an affine semiflow. Moreover, for every $x\in X$, $\widetilde F(\psi(x))=\pi(F_*\delta_x)=\pi(\delta_{Fx})=\psi(Fx)$.
		
		It remains to prove that $\psi$ is injective. 
		Let $\mu=\sum_{n=0}^{N-1}a_n\eta_n$ be a nonzero measure in $V$. Choose $n$ such that $a_n\neq 0$. Since all the $3N$ orbit points in the set $\{F^nx_0,F^ny_0,F^nz_0\mid 0\leq n<N\}$ are distinct, we have $\mu(\{F^nx_0\})=a_n$, $\mu(\{F^ny_0\})=-\frac{a_n}{2}$ and $\mu(\{F^nz_0\})=-\frac{a_n}{2}$. Thus every nonzero measure in $V$ is supported on at least three points. If $\psi(x)=\psi(y)$ for some $x,y\in X$, then $\delta_x-\delta_y\in V$. Hence $\delta_x=\delta_y$, and so $x=y$.

		Since $\eta_0\in V$, we have $\psi(x_0)=\frac12(\psi(y_0)+\psi(z_0))$. As $\psi$ is injective, $\psi(x_0)$ is not extreme in $Q$.
		Repeating the construction with $y_0$ or $z_0$ as the central point proves that each is also not absolutely extremal. If $\phi(x_0)=\phi(y_0)=\phi(z_0)$, then the three points belong to the same fiber, so the corresponding convex representations also prove that none of them is $\phi$-absolutely extremal.
	\end{proof}

	\subsection{One-Sided Circle Skew Products over Shaked-Monderer's Base}
	
	We examine the one-sided factor of the base flow in Shaked-Monderer's construction. For a two-sided subshift $X$, restriction to nonnegative coordinates defines a factor map $\pi:X\to X^+$, where $X^+=\pi(X)$. A circle-valued cocycle on $X$ need not factor through $\pi$. As we show below, this is the case for the cocycle constructed in \cite{Shaked-Monderer1989}. We then consider circle skew products defined directly over $X^+$.
	
	\begin{example}[{cf.~\cite[\S2, pp.~216--217]{Shaked-Monderer1989}}]\label{sm-example}
		In this subsection, let $X\subseteq\{-1,0,1\}^{\mathbb{Z}}$ be the base flow in the first construction of \cite[\S2]{Shaked-Monderer1989}, and let $p:(\sigma,X)\to(R_\alpha,\mathbb{T})$ be its factor map onto the irrational rotation.
		By \cite[p. 217]{Shaked-Monderer1989}, every fiber of $p$ contains at most three points. If $\xi=1/4-k\alpha$ or $\xi=3/4-k\alpha$ for some $k\in\mathbb{Z}$, then $p^{-1}(\xi)$ consists of exactly three points which agree outside coordinate $k$, where their values are $-1,0,1$. Every other fiber contains at most two points. The three points in each three-point fiber are pairwise doubly asymptotic and hence are not absolutely extremal by \cite[Proposition~1.1]{GlasnerMaon1986}. Shaked-Monderer constructed a continuous cocycle $g_{\mathrm{SM}}:X\to\mathbb{T}$ such that $S_0(x,\theta)=(\sigma x,\theta+g_{\mathrm{SM}}(x))$ defines a minimal homeomorphism on $X\times\mathbb{T}$ and the resulting flow is absolutely extremal \cite[pp. 217--219]{Shaked-Monderer1989}.

	\end{example}
	
	The cocycle $g_{\mathrm{SM}}$ does not factor through $\pi$. Indeed, choose $x,x'\in p^{-1}(1/4)$ such that $x(0)=-1$ and $x'(0)=0$. Since these points agree at every coordinate except $0$, we have $\pi(\sigma^m x)=\pi(\sigma^m x')$ for every $m\geq1$. 
	By the construction of $g_{\mathrm{SM}}$ in \cite[\S2, pp.~218--219]{Shaked-Monderer1989}, there exists a strictly increasing sequence of positive integers $\{m_n\}_{n\geq1}$ such that $g_{\mathrm{SM}}(\sigma^{m_n}x)-g_{\mathrm{SM}}(\sigma^{m_n}x')\ne0$ in $\mathbb{T}$ for every $n\geq1$.
	If $g_{\mathrm{SM}}=g^+\circ\pi$ for some $g^+:X^+\to\mathbb{T}$, then $g_{\mathrm{SM}}(\sigma^{m_n}x)=g_{\mathrm{SM}}(\sigma^{m_n}x')$ for all $n\geq1$, a contradiction.
	
	Let $g\in C(X^+,\mathbb{T})$. Consider the skew product $Y^+=X^+\times\mathbb{T}$ with $S(x^+,\theta)=(\sigma x^+,\theta+g(x^+))$. The projection $\varphi:Y^+\to X^+$ is a distal extension, since circle displacement within a fiber is preserved under iteration. The following proposition does not require $(S,Y^+)$ to be minimal.
	
	\begin{proposition}\label{semiflow-example}
		For every continuous $g:X^+\to\mathbb T$, the projection $\varphi:(S,Y^+)\to(\sigma,X^+)$ maps absolutely extremal points to absolutely extremal points. 
	\end{proposition}
	
	\begin{proof}
		Since $X^+$ is a factor of the minimal system $(\sigma,X)$, it is minimal. Let $d_X$ be any compatible metric on $X$, and let $d_{\mathbb{T}}$ be the usual rotation-invariant metric on $\mathbb{T}$. If $\pi(x)=\pi(x')$, then $x(k)=x'(k)$ for all $k\geq0$. Hence $\sigma^nx$ and $\sigma^nx'$ agree on all coordinates $k\geq-n$, so $d_X(\sigma^nx,\sigma^nx')\to0$. By uniform continuity and equivariance of $p$, we have $d_{\mathbb{T}}(p(x),p(x'))=d_{\mathbb{T}}(p(\sigma^nx),p(\sigma^nx'))\to0$. Thus $p$ is constant on the fibers of $\pi$. Since $\pi$ is a quotient map, there is a continuous factor map $p^+:X^+\to\mathbb{T}$ satisfying $p=p^+\circ\pi$. Consequently, $(p^+)^{-1}(\xi)=\pi(p^{-1}(\xi))$. Because the rotation is distal, $P[x^+]\subseteq(p^+)^{-1}(p^+(x^+))$. By Lemma~3.4(ii), every point whose $p^+$-fiber has at most two elements is absolutely extremal.
		
		Suppose that $x_1^+\in X^+$ is not absolutely extremal, and put $\xi=p^+(x_1^+)$.
		By Example~\ref{sm-example}, $(p^+)^{-1}(\xi)=\{x_1^+,x_2^+,x_3^+\}$, with the three points differing only at a coordinate $k\geq0$. Put $N=k+1$. For arbitrary $\theta\in\mathbb T$, define
		\[
		C_j=\sum_{i=0}^{N-1}g(\sigma^ix_j^+),\qquad
		y_j=(x_j^+,\theta+C_1-C_j),\qquad j=1,2,3.
		\]
		Then $y_1=(x_1^+,\theta)$ and $S^Ny_j=(\sigma^Nx_1^+,\theta+C_1)$ for $j=1,2,3$. For each $0\leq n<N$, the three points $S^ny_1,S^ny_2,S^ny_3$ are distinct, since their base coordinates differ at coordinate $k-n$. Moreover, for $0\leq n<m<N$, we have $(p^+\circ\varphi)(S^ny_j)=\xi+n\alpha\neq\xi+m\alpha=(p^+\circ\varphi)(S^my_\ell)$ for all $j,\ell\in\{1,2,3\}$. Thus the $3N$ points $S^ny_j$, $0\leq n<N$, $1\leq j\leq3$, are pairwise distinct. By Proposition \ref{prop:finite-coalescence}, $y_1$ is not absolutely extremal. Since $\theta$ was arbitrary, no point over $x_1^+$ is absolutely extremal.
		
	\end{proof}
	
	\subsection{A Substitution Counterexample}

	We construct a factor map between the minimal subshifts $(\sigma,X)$ and $(\sigma,Y)$ associated with two primitive substitutions of length four.
	Every point of $X$ has at most two preimages under $\sigma$, while three distinct substitution-fixed points in $Y$ have the same shift image. We use the four-adic factor maps and fiber-cardinality estimates to establish absolute extremality in $X$ and characterize the absolutely extremal points of $Y$. For the study of proximal and asymptotic pairs in two-sided constant-length substitution systems, see \cite{BlanchardDurandMaass2004}.
	
	For general substitution terminology, we refer to \cite[Chap.~5]{Queffelec2010}.
	Let $\mathcal{A}$ be a finite discrete alphabet with cardinality $|\mathcal{A}| \ge 2$. Let $\mathcal{A}^+$ denote the set of all non-empty finite words over $\mathcal{A}$, and $\mathcal{A}^{\mathbb{N}_0}$ the space of one-sided infinite sequences equipped with the canonical shift map $\sigma$ and the product topology. For a finite or infinite word $u$, write $u[i,j]=u(i)u(i+1)\cdots u(j)$ whenever these coordinates are defined. On $\mathcal A^{\mathbb N_0}$, we use the compatible metric given by $d(x,x)=0$ and $d(x,y)=2^{-\min\{n\in\mathbb N_0:x(n)\neq y(n)\}}$
	for $x\neq y$.
	
	A substitution $\theta$ on $\mathcal{A}$ is a map from $\mathcal{A}$ to $\mathcal{A}^+$, which naturally extends to words and infinite sequences by concatenation \cite[Def.~5.1]{Queffelec2010}. We consider substitutions of constant length $q\ge2$, so that $|\theta(\alpha)| = q$ for all $\alpha \in \mathcal{A}$.
	The language $\mathcal L_\theta$ consists of all finite subwords of $\theta^n(\alpha)$, where $n\geq0$ and $\alpha\in\mathcal A$. The substitution subshift is defined as the closed, shift-invariant space $X_\theta = \{x \in \mathcal{A}^{\mathbb{N}_0} \mid \text{every finite factor of } x \text{ belongs to } \mathcal{L}_\theta\}$. By the definition of the language, $\theta(X_\theta)\subseteq X_\theta$.
	
	If $\theta(\alpha_0)$ begins with $\alpha_0$ for some $\alpha_0\in A$, then $\theta$ has a fixed point $u=\lim_{n\to\infty}\theta^n(\alpha_0)\in A^{\mathbb{N}_0}$ \cite[proof of Prop.~5.1]{Queffelec2010}. A substitution $\theta$ is called \textit{primitive} if there exists an integer $k \ge 1$ such that for every $\alpha, \beta \in \mathcal{A}$, the letter $\beta$ occurs in $\theta^k(\alpha)$. If $\theta$ is primitive and $u$ is a $\theta$-fixed point, then $X_\theta=\overline{\{\sigma^n u:n\in\mathbb N_0\}}$
	\cite[Prop.~5.3]{Queffelec2010}.
	
	\begin{example}\label{ex:substitution}
		Let $\theta_X$ and $\theta_Y$ be the substitutions of length four on $\mathcal A_X=\{a,b,c,a'\}$ and $\mathcal A_Y=\{A,B,C\}$ given by
		\[ \theta_X(a) = a b c a ,~\theta_X(b) = b b c a ,~\theta_X(c) = c b c a' ,~\theta_X(a') = a' b c a'; \]
		\[ \theta_Y(A) = ABCA, \quad \theta_Y(B) = BBCA, \quad \theta_Y(C) = CBCA. \]
		Define a letter-to-letter map $\phi : \mathcal{A}_X \to \mathcal{A}_Y$ by
		$\phi(a) = A, \phi(b) = B, \phi(c) = C, \phi(a') = A.$
		Put $X=X_{\theta_X}$ and $Y=X_{\theta_Y}$. We use the same symbol $\phi$ for its extensions to finite words and one-sided infinite sequences by coordinatewise application. The identity $\phi\circ\theta_X=\theta_Y\circ\phi$ shows that the coordinatewise code maps $X$ into $Y$ and commutes with $\sigma$. 
		Since $\theta_Z(\alpha)$ begins with $\alpha$ for every $\alpha\in\mathcal A_Z$ and $Z\in\{X,Y\}$, each substitution has a fixed point beginning with every letter of its alphabet.
		Write $x_\alpha=\lim_n\theta_X^n(\alpha)$ and $y_\beta=\lim_n\theta_Y^n(\beta)$. Then $\phi(x_a)=\phi(x_{a'})=y_A$, $\phi(x_b)=y_B$ and $\phi(x_c)=y_C$.
	\end{example}
	
	\begin{lem}\label{lem:substitution-minimal}
		Both $(\sigma,X)$ and $(\sigma,Y)$ are minimal semiflows, and the code $\phi:(\sigma,X)\to(\sigma,Y)$ is a factor map.
	\end{lem}
	\begin{proof}
		Both substitutions are primitive. Indeed, every $\theta_X(\alpha)$ contains $b$ and $c$, while the union of the letters in $\theta_X(b)=bbca$ and $\theta_X(c)=cbca'$ is $\mathcal A_X$. Thus $\theta_X^2(\alpha)$ contains all four letters for every $\alpha$. Each $\theta_Y(\beta)$ already contains $A,B,C$.  By \cite[Prop.~5.5]{Queffelec2010}, both subshifts are minimal. 
		Since $\phi(X)$ is a nonempty closed forward-invariant subset of the minimal system $(\sigma,Y)$, we have $\phi(X)=Y$.
		
	\end{proof}
	
	\begin{lem}\label{asymptotic}
		The substitution-fixed points satisfy $\sigma y_A=\sigma y_B=\sigma y_C$, $\sigma x_a=\sigma x_b$, and $\sigma x_c=\sigma x_{a'}$. Moreover, $x_a$ and $x_c$ are not positively asymptotic. Consequently, $\{x_a,x_b\}$ and $\{x_c,x_{a'}\}$ are the two positive-asymptotic classes among the four $\theta_X$-fixed points.
	\end{lem}
	\begin{proof}
		For $\alpha\in\{A,B,C\}$, we have $y_\alpha=\alpha BCA\cdot\theta_Y(BCA)\cdot\theta_Y^2(BCA)\cdots$. Thus $\sigma y_A=\sigma y_B=\sigma y_C$. Similarly, $x_a$ and $x_b$ have the common tail $bca\cdot\theta_X(bca)\cdot\theta_X^2(bca)\cdots$, while $x_c$ and $x_{a'}$ have the common tail $bca'\cdot\theta_X(bca')\cdot\theta_X^2(bca')\cdots$. Thus $\sigma x_a=\sigma x_b$ and $\sigma x_c=\sigma x_{a'}$.
		
		For every $n\geq1$, $\theta_X^n(a)$ ends in $a$ and $\theta_X^n(c)$ ends in $a'$. Hence $x_a(4^n-1)=a$ and $x_c(4^n-1)=a'$, so $d(\sigma^{4^n-1}x_a,\sigma^{4^n-1}x_c)=1$ for every $n\geq1$. Thus $x_a$ and $x_c$ are not positively asymptotic, and the proof is complete.
	\end{proof}
	

	Let $\mathbb Z_4=\varprojlim_{n\geq1}\mathbb Z/4^n\mathbb Z$ be the group of four-adic integers, and let $R:\mathbb Z_4\to\mathbb Z_4$ be given by $R(q)=q+1$. We identify each integer with its compatible sequence of residues. 
	For adding-machine factors of constant-length substitution systems, see \cite{Dekking1978}, and for recognizability and substitution factors, see \cite{BealPerrinRestivo2023,BustosKellendonkYassawi2025,Queffelec2010}. We establish the required one-sided block structure directly.
	
	\begin{lem}\label{proximal}
		Let $\mathcal F_X=\{x_a,x_b,x_c,x_{a'}\}$ and $\mathcal F_Y=\{y_A,y_B,y_C\}$. For either $Z\in \{X,Y\}$, there is a factor map $p_Z:(\sigma,Z)\to(R,\mathbb Z_4)$ such that for each $z\in\mathcal F_Z$,
		$
		P_Z[z]=\mathcal F_Z=p_Z^{-1}(0).
		$
		Moreover,
		$
		p_Z^{-1}(r+4^n\mathbb Z_4)=Z_{n,r},~ Z_{n,r}=\sigma^r\theta_Z^n(Z),
		~ n\geq1,~ 0\leq r<4^n.
		$
	\end{lem}
	\begin{proof}
		Fix $Z=X$ or $Y$, and write $(\beta,\gamma)=(b,c)$ or $(B,C)$, respectively. Put $W_n=\theta_Z^{n-1}(\beta\gamma)$. We first show that, for every $u\in Z$, the occurrence positions of $W_n$ in $\theta_Z^n(u)$ are exactly $4^{n-1}+j4^n$, $j\geq0$. For $n=1$, every substitution word has $\beta\gamma$ at positions $1,2$ and has a last letter different from $\beta$. Hence $\beta\gamma$ occurs exactly at position $1$ in each substitution block and never across a block boundary. Similarly, $\beta\beta$ occurs only at the beginning of $\theta_Z(\beta)$.
		Suppose the assertion holds for $n$. Since $W_{n+1}=\theta_Z(W_n)$ begins with $\beta\beta$, every occurrence of $W_{n+1}$ in $\theta_Z^{n+1}(u)$ begins at a level-one substitution-block boundary. As each $\theta_Z(\alpha)$ begins with $\alpha$, the aligned substitution blocks uniquely determine their preimage letters. Hence desubstitution yields an occurrence of $W_n$ in $\theta_Z^n(u)$. By the induction hypothesis, its starting position is $4^{n-1}+j4^n$, so the occurrence of $W_{n+1}$ begins at $4^n+j4^{n+1}$. Conversely, applying $\theta_Z$ to each occurrence of $W_n$ gives an occurrence of $W_{n+1}$ at the corresponding position. This proves the assertion.
		
		For $n\geq1$ and $0\leq r<4^n$, put $Z_{n,r}=\sigma^r\theta_Z^n(Z)$. Each $Z_{n,r}$ is compact. Since the orbit of any $\theta_Z$-fixed point is dense in $Z$ and $\sigma^{r+4^nj}z=\sigma^r\theta_Z^n(\sigma^jz)$ for every fixed point $z$, we have $Z=\bigcup_{0\leq r<4^n}Z_{n,r}$. If $z\in Z_{n,r}$, then $W_n$ occurs infinitely often in $z$, and every sufficiently large occurrence position $k$ satisfies $k+r\equiv4^{n-1}\pmod{4^n}$. Hence $Z_{n,r}\cap Z_{n,s}=\varnothing$ whenever $r\ne s$. Thus $\{Z_{n,r}:0\leq r<4^n\}$ is a finite clopen partition of $Z$.
		Define $r_n(z)\in\{0,\ldots,4^n-1\}$ by $z\in Z_{n,r_n(z)}$. If $s=r+4^nj$, where $0\leq r<4^n$ and $0\leq j<4$, then $\sigma^s\theta_Z^{n+1}(Z)=\sigma^r\theta_Z^n(\sigma^j\theta_Z(Z))\subseteq Z_{n,r}$. Hence $r_{n+1}(z)\equiv r_n(z)\pmod{4^n}$. Moreover, $\sigma^{4^n}\theta_Z^n=\theta_Z^n\sigma$ gives $r_n(\sigma z)\equiv r_n(z)+1\pmod{4^n}$.
		
		Define $p_Z:Z\to\mathbb{Z}_4$ by $p_Z(z)=(r_n(z))_{n\geq1}$. Since each $r_n$ is continuous, $p_Z$ is continuous, and $p_Z(\sigma z)=p_Z(z)+1$. Every $\theta_Z$-fixed point maps to $0$, so $p_Z(Z)$ contains $\mathbb{N}_0$. Since $\mathbb{N}_0$ is dense in $\mathbb{Z}_4$ and $p_Z(Z)$ is closed, $p_Z$ is surjective. By construction, $p_Z^{-1}(r+4^n\mathbb{Z}_4)=Z_{n,r}=\sigma^r\theta_Z^n(Z)$ for $n\geq1$ and $0\leq r<4^n$. Since the adding machine is distal, we have $P_Z[z]\subseteq p_Z^{-1}(p_Z(z))$ for all $z\in Z$.
		
		Moreover, $p_Z^{-1}(0)=\bigcap_{n\geq1}\theta_Z^n(Z)$. If $z$ belongs to this intersection and $\alpha=z(0)$, then $z[0,4^n-1]=\theta_Z^n(\alpha)$ for every $n\geq1$, since $\theta_Z$ preserves the first letter. Hence $z$ is the $\theta_Z$-fixed point beginning with $\alpha$. Conversely, every $\theta_Z$-fixed point belongs to the intersection. Therefore $p_Z^{-1}(0)=\mathcal F_Z$.
		
		Finally, for any $z,z'\in\mathcal F_Z$ and $n\geq1$, both points contain the common block $\theta_Z^{n-1}(\beta)$ on $[4^{n-1},2\cdot4^{n-1}-1]$. Thus $d(\sigma^{4^{n-1}}z,\sigma^{4^{n-1}}z')\leq2^{-4^{n-1}}\to0$. Hence $\mathcal F_Z\subseteq P_Z[z]$ for every $z\in\mathcal F_Z$. Together with $P_Z[z]\subseteq p_Z^{-1}(p_Z(z))=p_Z^{-1}(0)=\mathcal F_Z$, this gives $P_Z[z]=F_Z=p_Z^{-1}(0)$, for every $z\in\mathcal F_Z$.
	\end{proof}
	
	\begin{proposition}\label{prop:whole-extension}
		Every point of $(\sigma,X)$ is absolutely extremal.
	\end{proposition}
	
	\begin{proof}
		Write $\theta=\theta_X$, $\mathcal A=\mathcal A_X$ and $p=p_X$. We first show that $|p^{-1}(q)|\le2$ for every $q\in\mathbb Z_4\setminus\mathbb Z$.
		
		Fix $q=(r_n)_{n\geq1}\in\mathbb{Z}_4\setminus\mathbb{Z}$, where $0\leq r_n<4^n$, and put $r_0=0$, $d_n=(r_{n+1}-r_n)/4^n$ and $L_n=4^n-r_n$. Then $d_n\in\{0,1,2,3\}$ and $r_n=\sum_{j=0}^{n-1}d_j4^j$. Since $q\notin\mathbb{Z}$, the digits $(d_n)$ are neither eventually $0$ nor eventually $3$. Hence $d_n<3$ for infinitely many $n$, and $L_{n+1}-L_n=(3-d_n)4^n\geq0$ implies $L_n\to\infty$.
		
		For $0\leq i\leq3$, define $c_i:A\to A$ by $c_i(\alpha)=\theta(\alpha)(i)$. Then $c_0=\operatorname{id}$, $c_1\equiv b$, $c_2\equiv c$, and $c_3=h$, where $h(a)=h(b)=a$ and $h(c)=h(a')=a'$. Thus $|c_i(A)|\leq2$ for $i=1,2,3$.
		
		Fix $n\geq1$ and choose $m>n$ such that $d_j\neq0$ for some $n\leq j<m$. Put $K=\sum_{j=n}^{m-1}d_j4^{j-n}$, so $r_m=r_n+4^nK$. For any $x\in p^{-1}(q)$, Lemma 4.7 gives $x=\sigma^{r_m}\theta^m(u)$ for some $u\in X$. The level-$n$ block of $\theta^m(u)$ starting at coordinate $4^nK$ is $\theta^n(v)$, where $v=\theta^{m-n}(u(0))(K)$. Since the base-four digits of $K$ are $d_n,\ldots,d_{m-1}$, we have $v=(c_{d_n}\circ\cdots\circ c_{d_{m-1}})(u(0))$. Consequently, $x[0,L_n-1]=\theta^n(v)[r_n,4^n-1]$.
		
		As at least one of $d_n,\ldots,d_{m-1}$ is nonzero and $|c_i(A)|\leq2$ for $i=1,2,3$, the set $(c_{d_n}\circ\cdots\circ c_{d_{m-1}})(A)$ has at most two elements. Therefore the points of $p^{-1}(q)$ have at most two distinct prefixes of length $L_n$. Since $L_n\to\infty$, it follows that $|p^{-1}(q)|\leq2$. By Lemma 4.7 and Lemma 3.4(ii), applied to the one-point factor, every point in such a fiber is absolutely extremal.
		
		Next, we prove that $|\sigma^{-1}(x)|\le2$ for every $x\in X$. If $\sigma u=x$, then $p(u)=p(x)-1$, so $i=r_1(u)$ is determined by $x$. For $i=1,2,3$, the first letter $u(0)$ belongs respectively to $\{b\}$, $\{c\}$ and $\{a,a'\}$. If $i=0$, then $u=\theta(v)$ for some $v\in X$, and $x(2)=u(3)=h(u(0))$. Since every fiber of $h$ has at most two letters, there are at most two possibilities for $u(0)$. As the remaining coordinates of $u$ are determined by $\sigma u=x$, we have $|\sigma^{-1}(x)|\le2$.
		
		It remains to consider integer fibers. Since $(\sigma,X)$ is minimal, $\sigma$ is surjective. For $k\geq1$, every point of $p^{-1}(k)$ has a $k$-step preimage in $p^{-1}(0)$, so $p^{-1}(k)=\sigma^k(p^{-1}(0))$. By Lemma~\ref{asymptotic}, $\sigma x_a=\sigma x_b$ and $\sigma x_c=\sigma x_{a'}$. Hence $p^{-1}(k)=\{\sigma^k x_a,\sigma^k x_c\}$ and $|p^{-1}(k)|\leq2$. By Lemmas \ref{proximal} and \ref{lem:two-point-criteria}(ii), every point of $p^{-1}(k)$ is absolutely extremal.
		
		For $x\in p^{-1}(0)$, the point $\sigma x\in p^{-1}(1)$ is absolutely extremal. Since $|\sigma^{-1}(\sigma x)|\leq2$, Lemma \ref{lem:two-point-criteria}(iii) implies that $x$ is absolutely extremal. Finally, if $x\in p^{-1}(-k)$ for some $k\geq1$, then $\sigma^kx\in p^{-1}(0)$. Repeated application of Lemma \ref{lem:two-point-criteria}(iii), using $|\sigma^{-1}(z)|\leq2$ for every $z\in X$, shows that $x$ is absolutely extremal.
		
	\end{proof}

	\begin{proposition}\label{prop:factor-classification}
		Let $D=\{0,-1,-2,\ldots\}\subseteq\mathbb Z_4$. For $q\in\mathbb{Z}_4$, if $q\in D$, then $|p_Y^{-1}(q)|=3$; otherwise, $|p_Y^{-1}(q)|=1$.
		For $y\in Y$, absolute extremality, distality and the condition $p_Y(y)\notin D$ are equivalent. In particular, the non-absolutely extremal points of $Y$ form a countable dense subset.
	\end{proposition}
	\begin{proof}
		Since $\theta_Y(\alpha)=\alpha BCA$ for every $\alpha\in A_Y$, we have $\theta_Y^{n+1}(\alpha)=\theta_Y^n(\alpha)\theta_Y^n(BCA)$. Hence $\theta_Y^n(A)$, $\theta_Y^n(B)$ and $\theta_Y^n(C)$ agree at every coordinate except the first.
		
		Let $q\notin D$, and let $r_n\in\{0,\ldots,4^n-1\}$ be its residue modulo $4^n$. Since $q\neq0$, we have $r_n\geq1$ for all sufficiently large $n$. Moreover, $q\notin D$ implies that its base-four digits are not eventually $3$, so $L_n=4^n-r_n\to\infty$. By Lemma 4.7, every $y\in p_Y^{-1}(q)$ can be written as $y=\sigma^{r_n}\theta_Y^n(u)$ for some $u\in Y$. Thus $y[0,L_n-1]=\theta_Y^n(u(0))[r_n,4^n-1]$. For sufficiently large $n$, this prefix is independent of $u(0)$, since $r_n\geq1$ and the words $\theta_Y^n(\alpha)$ agree at every positive coordinate. As $L_n\to\infty$, we obtain $|p_Y^{-1}(q)|=1$. Since $(R,\mathbb{Z}_4)$ is distal, the point in this singleton fiber is distal and hence absolutely extremal by Corollary~\ref{cor:first_countable_absolute}.
		
		Fix $k\geq1$ and choose $m\geq1$ such that $4^m\geq k$. Since every substitution word $\theta_Y(\alpha)$ ends in $A$, the word $\theta_Y^n(\alpha)$ ends in $\theta_Y^m(A)$ whenever $n>m$. Thus its suffix of length $k$ is independent of both $\alpha$ and $n$ for $n>m$. Denote this common suffix by $w_k$.
		For $n>m$, the residue of $-k$ modulo $4^n$ is $r_n=4^n-k$. By Lemma \ref{proximal}, every $y\in p_Y^{-1}(-k)$ has the form $y=\sigma^{4^n-k}\theta_Y^n(u)$ for some $u\in Y$. Hence $y[0,k-1]=w_k$. Moreover, $p_Y(\sigma^ky)=0$, so $\sigma^ky\in\{y_A,y_B,y_C\}$. Therefore $p_Y^{-1}(-k)\subseteq\{w_ky_A,w_ky_B,w_ky_C\}$.
		Conversely, by surjectivity and equivariance, $\sigma^k(p_Y^{-1}(-k))=p_Y^{-1}(0)=\{y_A,y_B,y_C\}$. Hence $p_Y^{-1}(-k)=\{w_ky_A,w_ky_B,w_ky_C\}$. The same identity holds for $k=0$, with $w_0$ the empty word.  Hence $|p_Y^{-1}(-k)|=3$ for every $k\geq0$.
		
		For each $k\geq0$, the three points of $p_Y^{-1}(-k)$ agree at every coordinate except $k$, where their values are $A,B,C$. Their $(k+1)$-st shift images coincide, while their $n$-th shift images are pairwise distinct for every $0\leq n\leq k$, since they differ at coordinate $k-n$. If $0\leq n<m\leq k$, then the corresponding orbit points are also distinct, since their images under $p_Y$ are $-k+n$ and $-k+m$, respectively. Thus the $3(k+1)$ orbit points preceding coalescence are pairwise distinct. By Proposition~\ref{prop:finite-coalescence}, no point of $p_Y^{-1}(-k)$ is absolutely extremal. These points are also non-distal because their $(k+1)$-st shift images coincide. Together with the singleton-fiber case, this proves the characterization.
		
		Let $B=p_Y^{-1}(D)$. Since $|p_Y^{-1}(-k)|=3$ for every $k\geq0$, the set $B$ is countably infinite. Let $U\subseteq Y$ be nonempty and open. By minimality and compactness, there exists $M\geq0$ such that $Y=\bigcup_{j=0}^M\sigma^{-j}(U)$. Choose $z\in Y$ with $\sigma^Mz=y_A$. Then $\sigma^jz\in U$ for some $0\leq j\leq M$. Since $\sigma^{M-j}(\sigma^jz)=y_A$ and $p_Y(y_A)=0$, equivariance gives $p_Y(\sigma^jz)=-(M-j)\in D$. Thus $U\cap B\neq\varnothing$, so $B$ is dense in $Y$.
	\end{proof}
	
	\begin{thm}\label{thm:factor-counterexample}
		There exist minimal one-sided substitution subshifts $(\sigma,X)$ and $(\sigma,Y)$ with noninjective shift maps and a factor map $\phi:(\sigma,X)\to(\sigma,Y)$ such that every point of $X$ is absolutely extremal, whereas in $Y$ absolute extremality is equivalent to distality and the non-absolutely extremal points form a countable dense subset.
	\end{thm}
	\begin{proof}
		Let $\phi:(\sigma,X)\to(\sigma,Y)$ be the factor map in Example~\ref{ex:substitution}. By Proposition \ref{prop:whole-extension}, every point of $X$ is absolutely extremal, while Proposition~\ref{prop:factor-classification} shows that absolute extremality and distality coincide in $Y$ and that the non-absolutely extremal points form the countable dense set $p_Y^{-1}(D)$. In particular, $x_b$ is absolutely extremal, but $\phi(x_b)=y_B$ is not. 
		By Lemma~\ref{asymptotic}, $\sigma x_a=\sigma x_b$ and $\sigma y_A=\sigma y_B$, whereas $x_a\neq x_b$ and $y_A\neq y_B$. Hence both shift maps are noninjective.
	\end{proof}
	
	\begin{remark}\label{rem:whole-extension}
		By Proposition~\ref{prop:factor-classification}, the point $y_*:=\sigma y_A=\sigma y_B=\sigma y_C$ is absolutely extremal, but $y_A,y_B,y_C$ are not. Since $p_Y(y_*)=1$ and $p_Y^{-1}(0)=\{y_A,y_B,y_C\}$, we have $\sigma^{-1}(\{y_*\})=\{y_A,y_B,y_C\}$. Thus the bound $2$ in Lemma 3.4(iii) is sharp, even for minimal one-sided substitution semiflows. In fact, $y_*$ is the only point of $Y$ with more than one preimage under $\sigma$. 
	\end{remark}

\end{document}